\pdfoutput=1
\documentclass[]{interact}
\usepackage[utf8]{inputenc}
\usepackage{multirow}
\usepackage{placeins}
\usepackage{natbib}
\bibpunct[, ]{(}{)}{;}{a}{}{,}

\usepackage[hidelinks]{hyperref}
\hypersetup{pdftitle={A Transformer that estimates the throughput of serial production lines from the processing-time distribution of each station}, pdfauthor={Silvestro Vespoli}}
\theoremstyle{plain}
\newtheorem{proposition}{Proposition}

\begin{document}

\articletype{ARTICLE}

\title{A Transformer that estimates the throughput of serial production lines from the processing-time distribution of each station}

\author{
\name{Silvestro Vespoli\thanks{CONTACT Silvestro Vespoli. Email: silvestro.vespoli@unina.it}}
\affil{Department of Chemical, Materials and Production Engineering, University of Naples Federico II, Naples, Italy}
}

\maketitle

\begin{abstract}
Designing a serial production line can require throughput estimates for thousands of configurations, each needing its own simulation. Decomposition methods, which approximate the line by a chain of two-machine lines, are faster, but each is derived for a given blocking rule and failure model. We train a Transformer on simulated lines to estimate throughput from each station's processing-time distribution and buffer capacities. The model covers finite buffers, card limits on work in process, or both, and machines that fail during operation. Against simulation, its mean absolute percentage error is about 0.06\% on new lines of up to 40 reliable machines generated like the training lines, and about 0.2\% on test sets that add unreliable machines and up to 80 stations. On independently generated transfer lines of unreliable machines, the error is 0.16\%, against more than 4\% for two decompositions designed for them. In a design study of a camshaft line, the model chooses buffer sizes and the machines to repair faster. Before the check by simulation, its designs miss the throughput targets less often than those chosen with decompositions or simulation. Search and check take about one minute, against 13 minutes for a search by simulation with its check.
\end{abstract}


\section{Introduction}\label{sec:intro}

In a serial production line every part visits the same stations in the same order. Processing times vary from part to part and machines occasionally fail. A station is starved when no part has arrived from upstream and blocked when there is no room downstream for its part. Buffers between the stations absorb part of these fluctuations. The rate at which finished parts leave the last station, the throughput (TH), therefore depends on the processing times of all stations, on the capacity of the buffers and on where the stations stand along the line. A designer who considers enlarging a buffer or repairing a machine faster wants to know how many parts per hour the line will then deliver.

How a line reacts to a full buffer depends on its rules. In the open lines we study, raw parts are always available to the first station. When the downstream buffer is full, a machine either finishes its part and holds it until space becomes free (blocking after service, BAS) or does not start the next part (blocking before service, BBS). Other lines limit the number of parts inside them. In a constant work-in-process (CONWIP) line a fixed number of cards circulates, and a part can enter only when a card is free. We study open lines under both blocking rules and CONWIP lines with unlimited or BAS buffers. In each case machines may be reliable or may fail while they work.

The designer's question has an exact answer only for a few of these lines. Mean value analysis (MVA) gives exact throughput for CONWIP lines with exponential processing times and unlimited buffers. Markov chains give exact solutions for short lines with small buffers. For longer lines, decomposition methods split the line into two-machine blocks linked by flow equations \citep{Gershwin1987,DalleryDavidXie1988,DalleryGershwin1992}. The equations depend on the blocking rule and the assumptions about processing times and failures \citep{BuzacottShanthikumar1993,ColledaniTolio2011,Bierbooms2013}. Simulation accommodates all these cases, but a design search can require thousands of separate simulations.

Repeated simulation can be avoided by simulating many lines once and training a neural network on them. Such networks can estimate throughput for new combinations of stations and buffers \citep{Dieleman2023,Sudbeck2024}. Some methods fit a network for each line length or summarise the whole line in a few quantities \citep{Kim2024,Koyuncuoglu2026,Adwan2026}. Others describe each processing-time distribution by a few of its moments \citep{Baron2024,Sherzer2025tandem}. Line summaries can lose information about station position, and moments can lose information about distribution shape. Two distributions with the same mean and variance can differ in shape, and both the shape and the position of a station affect how often a long operation blocks its upstream neighbour or starves its downstream neighbour. Whether one estimator can account for distribution shape and station position across blocking rules, machine failures and line lengths remains open.

Such an estimator has to read each station with its whole processing-time distribution, keep the order in which parts visit the stations and accept lines of any length. A serial line is a sequence of stations, much as a sentence is a sequence of words. The Transformer \citep{Vaswani2017}, the type of neural network on which current language models are built, was designed for such sequences. It describes each element by a vector and lets every element weigh all the others, with weights that can depend on their distance. On a line, this lets the estimate account for every station that can block or starve another, whether it stands next to it or far along the line. We therefore describe each station by one vector that contains its adjacent buffers and its processing-time distribution, and give the vectors to a Transformer in line order. The distribution enters through its quantiles, the times by which given fractions of operations finish. The same model also estimates throughput on transfer lines, where all machines share a cycle time and can fail while working, because the time spent on repairs is counted in the processing time of each part.

We test one model against simulation on all the line types studied (Section~\ref{sec:accuracy}). On average its absolute percentage errors are smaller than those of the approximate MVA of \citet{HoppSpearman2011} on CONWIP lines with unlimited buffers and of the decomposition of \citet{Bierbooms2013} on open BAS lines (Section~\ref{sec:analytic}). On transfer lines generated separately from the training data, with up to 80 machines and parameters mostly within the training ranges, the Transformer is more accurate on average than both the algorithm of \citet{DalleryDavidXie1988} (DDX) and the multiple-failure-mode (MFM) decomposition of \citet{TolioMatta1998} (Section~\ref{sec:ddx}).

Omitting the quantiles raises errors on lines with highly variable times, and ignoring station order and interactions raises errors on lines with finite buffers. On BAS lines longer than those used for training, the Transformer is the most accurate network tested (Section~\ref{sec:quantiles}).

In a design search inspired by a camshaft line, the Transformer evaluates candidate buffer allocations for each choice of machines to repair faster, and simulation checks the selected designs against their throughput targets (Section~\ref{sec:buffer}). In a second study, on longer synthetic transfer lines and BAS lines whose processing-time distributions vary from station to station, the Transformer evaluates the allocations of a fixed number of buffer places in a search for the highest throughput.

\section{Related work}\label{sec:related}

The throughput of serial lines has been estimated by analytical methods, by simulation metamodels and by neural networks trained on families of lines. Short lines with small buffers, such as transfer lines of two or three machines, have exact solutions as Markov chains. For longer lines, \citet{DalleryGershwin1992} and \citet{Papadopoulos1996} review decomposition methods, and \citet{Li2009} bring these surveys up to date. \citet{Gershwin1987} wrote the decomposition equations for the transfer line with a common deterministic processing time, and \citet{DalleryDavidXie1988} solved them with a simpler iterative algorithm, the DDX algorithm we use as a baseline. \citet{TolioMatta1998} decompose the line into two-machine lines that keep the failures of the other machines as separate modes, each with its own repair probability, and \citet{Tolio2002} analyse such a two-machine line. This MFM decomposition, which \citet{GershwinWerner2007} extend to closed loops, is our second baseline for unreliable machines. \citet{ColledaniTolio2011} extend decomposition to general repair times and multiple failure modes. For single-server tandem queues with general service times and BAS, \citet{Bierbooms2013} give the decomposition that we use as the BAS baseline.

CONWIP \citep{Spearman1990} closes a line with a fixed number of cards and turns it into a closed queueing network. With exponential times its throughput follows exactly from mean value analysis \citep{ReiserLavenberg1980}, and \citet{HoppSpearman2011} extend the analysis approximately to general times using each station's squared coefficient of variation (SCV), the variance of its processing time divided by the squared mean. This approximation is our CONWIP baseline.

Where no analytical method applies, throughput comes from simulation. Max-plus algebra \citep{Baccelli1992} writes the departure times of open and closed lines as a recursion, and \citet{Krivulin1995} uses it to model and simulate tandem queues with finite and infinite buffers. We use such a recursion as our simulator. Its cost matters in design, because buffer allocation and line design procedures call a throughput evaluator thousands of times per design \citep{GershwinSchor2000,Demir2014}.

Failures, setups and other outages of a station can be folded into its processing time. \citet{HoppSpearman2011} call the result the \emph{effective process time} and give its mean and SCV as functions of the outages, which then enter their queueing approximations. \citet{Jacobs2003} measure effective process times from the arrival and departure events of lots, without identifying the outages. \citet{Kock2008a} and \citet{Kock2008b} extend the measurement to flow lines with finite buffers. From these events they compute one effective process time per lot, leaving out the time the machine spends blocked or starved. They fit distributions to these times, and an aggregate model of the line then predicts its throughput and flow time. With much blocking, they find that mean and variance no longer suffice and the shape of the fitted distribution matters. Our model also describes an unreliable machine by the distribution of its effective process time and gives the shape of that distribution to the estimator.

Learned throughput estimators belong to the wider class of simulation metamodels, which replace the simulator with a function fitted to its outputs. Earlier studies examine how robust neural metamodels are \citep{SabuncuogluTouhami2002} and compare them with genetic programming \citep{CanHeavey2012}, and reviews cover machine learning in manufacturing \citep{Wuest2016} and the evaluation methods for production lines, learned ones included \citep{Koyuncuoglu2024}. Most metamodels are fitted to one system with a fixed set of inputs, and a few cover a family of lines. \citet{LiuSuLin1996} fit a regression to simulations of a balanced five-station line with gamma times and extend it to other lengths with an analytical factor, which they test on balanced lines of 12 to 40 stations. Stations of different variability enter only through the mean of their SCVs. \citet{Tsadiras2013} train a network on balanced reliable lines and use it inside a buffer allocation procedure.

Other networks have been trained on families of serial lines. \citet{Dieleman2023} approximate the throughput of finite-buffer multi-server tandem lines whose service rates, number of stations, buffers and servers vary, inject analytical queueing knowledge into the training data and use the network to allocate buffers and service rates. \citet{Sudbeck2024} model milkrun-supplied flow lines with a recurrent network of gated units. Trained on lines of four and six machines with exponential times and blocking after service, it is applied to lines of 2 to 30 machines. On unbalanced lines its mean absolute percentage error (MAPE) is about 1\% with four to six machines and grows outside this range, most on two-machine lines. \citet{Vespoli2023} train a network on balanced CONWIP lines of 5 to 15 stations with gamma processing times, over a grid of gamma shapes and line lengths.

Several studies of unreliable lines train one model for each line length or for a narrow range of lengths. \citet{Kim2024} study synchronous lines of 2 to 5 machines with Weibull up- and downtimes. Their most accurate model is a long short-term memory (LSTM) recurrent network fed with ten copies of the whole parameter vector, so it does not read the machines in line order. They credit its advantage to its larger number of parameters and leave a single network for any number of machines to future work. \citet{Koyuncuoglu2026} trains deep networks, deep kernel learning and a hybrid of gradient boosting and a physics-inspired network on lines with deterministic processing times, finite buffers and 5, 6 or 9 machines. Each machine is described only by its mean effective rate, and the inputs also include the throughput bounds with zero and with unlimited buffers. \citet{Adwan2026} model discrete-time lines of 2 to 20 unreliable machines. Their accuracy falls as the lines grow, less for gradient-boosted trees on aggregate features and more for an LSTM that processes the machine inputs in line order. \citet{Karampotsis2023} train one network for each length of short lines without buffers.

Another approach trains a model of one station and connects copies of it into networks. \citet{ChambersMountCampbell2002} train a network as a generic queueing node, which maps the histograms of interarrival and service times to the histogram of departures, and connect such nodes into networks. \citet{TanKhayyati2022} and \citet{KhayyatiTan2022} learn building blocks for delay, batching, merge, split and multi-server stations, described by the mean, coefficient of variation and autocorrelation of arrivals and services. Each block is trained once, and the blocks are composed to evaluate open networks with unlimited buffers, which \citet{TanKhayyati2022} test on lines of up to 25 identical stations with Weibull times. \citet{Baron2024} estimate the stationary distribution of a single-server queue with general interarrival and service times from five moments of each, and \citet{Sherzer2025tandem} extends the approach to tandem queues with unlimited buffers, station by station. These models accept general distributions, as histograms or moments, on open networks without blocking.

An estimator for a whole family of lines must accept lines of different lengths, and several network designs do so. Deep Sets \citep{Zaheer2017} process each element separately, sum the results and ignore their order. Recurrent networks process the elements one after another, as in \citet{Sudbeck2024}, and a bidirectional LSTM processes the line in both directions. Transformers \citep{Vaswani2017} let each element attend to all others, and linear attention biases \citep{Press2022} encode distance so that a model trained on short sequences applies to longer ones.

Graph neural networks pass messages along the arcs of a graph \citep{Gilmer2017,Xu2019}. RouteNet \citep{Rusek2020} estimates delay and jitter in computer networks, which are also networks of queues, and RouteNet-Fermi \citep{FerriolGalmes2023} applies to topologies larger than those seen in training. In manufacturing, graph networks with attention learn one real line from its time series and predict its bottlenecks \citep{Lai2023} or its throughput \citep{Waseem2026}. In a serial line stations are linked only to their immediate neighbours, so we also compare attention across the whole line with message passing between neighbouring stations.


\section{Problem formulation}\label{sec:problem}

Given the stations, buffers and rules for moving parts through a serial line, we seek its long-run throughput as a fraction of the capacity of its slowest station. We estimate this quantity for a new line from examples of simulated lines, including lines whose machines can fail during operation.

\subsection{The serial line and its throughput}\label{sec:line}

\begin{figure}[t]\centering
\includegraphics{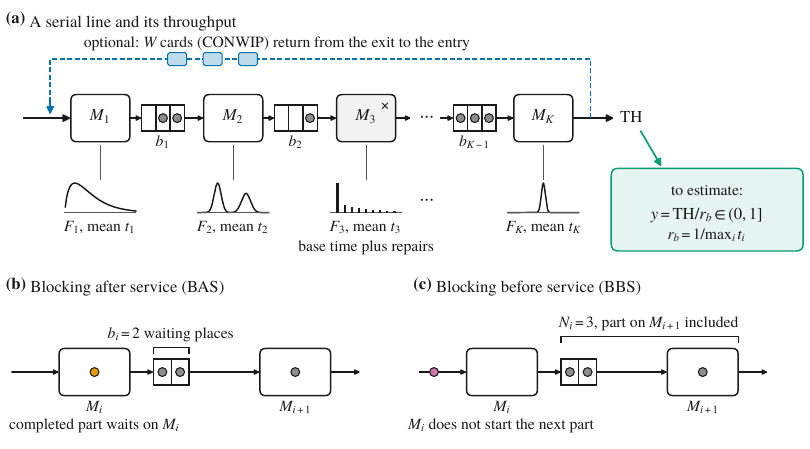}
\caption{A serial line with an optional CONWIP loop. (a) At the unreliable station (grey), the base time is the duration of an operation without a failure. A repair adds to this time. (b) With blocking after service, the completed part waits on the machine when the buffer is full. (c) With blocking before service, a full buffer prevents the machine from starting the next part.}\label{fig:line}
\end{figure}

Parts of one type visit $K$ single-machine stations in a fixed order (Figure~\ref{fig:line}a). At station $i$ the processing time $\tau_i$ of a part has distribution $F_i$, mean $t_i$ and squared coefficient of variation $c_i^2=\mathrm{Var}(\tau_i)/t_i^2$. The distribution can have any shape and can differ from one station to the next. Processing times are independent across parts and stations. Buffer $i$ lies between stations $i$ and $i+1$. The blocking rule determines how its capacity is counted.

A finite buffer can block the machine that feeds it (Figure~\ref{fig:line}b,c). Under BAS, station $i$ finishes its part and holds it until one of the $b_i$ waiting places becomes free. If $b_i=0$, the machine holds the part until it can pass directly to station $i+1$. Under BBS, station $i$ waits for room downstream before starting a part. The capacity $N_i$ includes the waiting places and the place on station $i+1$.

On an open line, raw parts are always available to the first station and finished parts can always leave the last. On a CONWIP line, each part needs a free card to enter and returns it on leaving the last station. The $W$ cards thus limit the line to $W$ parts. The model covers open lines with BAS or BBS and CONWIP lines with unlimited buffers or finite BAS buffers. In each case machines can be reliable or can fail during an operation (Section~\ref{sec:failures}).

The long-run throughput $\mathrm{TH}$ is the rate at which parts leave the last station. The station with the largest mean processing time is the \emph{bottleneck}. Every part visits this station, so line throughput cannot exceed its capacity, the bottleneck rate $r_b=1/\max_i t_i$. The model estimates the normalised throughput
\begin{equation}\label{eq:y}
  y = \mathrm{TH}/r_b \in (0, 1],
\end{equation}
the fraction of bottleneck capacity that the line delivers.

Most lines deliver less than the bottleneck rate because their stations interfere with each other. During a long operation, downstream machines can use up their waiting parts and stand idle. Meanwhile the upstream buffer can fill and block the preceding machine. How often this happens depends on the processing-time distributions and the space available on either side of the station. Moving a slow station can therefore change throughput even when the machines and buffer capacities stay the same.

\subsection{Simulation by a max-plus recursion}\label{sec:sim}

In general $y$ has no closed form, and we obtain it by simulation. The simulator records when each part leaves each station. The departure rate at the last station, divided by $r_b$, gives the simulated value of $y$ used as a training label. Let $D_i(n)$ denote the time part $n$ leaves station $i$ and $\tau_i(n)$ its processing time there. Under BAS, service starts at $S_i(n)$ once the part has arrived from station $i-1$ and the previous part has left station $i$. Service ends at $C_i(n)$ after $\tau_i(n)$ units of time. For a finite buffer with $b_i$ waiting places, the completed part can move on once part $n-b_i-1$ has left station $i+1$. The start, completion and departure times thus satisfy
\begin{align}
  S_i(n) &= \max\{D_{i-1}(n),\, D_i(n-1)\},\qquad C_i(n) = S_i(n) + \tau_i(n),\label{eq:bas-s}\\
  D_i(n) &= \max\{C_i(n),\, D_{i+1}(n-b_i-1)\}.\label{eq:bas-d}
\end{align}
For an unlimited buffer, including the one after the last station, the downstream departure term drops out. Under BBS, station $i$ waits until part $n-N_i$ has left station $i+1$ before it starts processing part $n$. The part leaves as soon as service ends, giving
\begin{equation}\label{eq:bbs}
  D_i(n) = \max\{D_{i-1}(n),\, D_i(n-1),\, D_{i+1}(n-N_i)\} + \tau_i(n).
\end{equation}
We set $D_i(n)=0$ for $n\le 0$. On an open line $D_0(n)=0$ because raw parts are always available. On a CONWIP line the card for part $n$ becomes available when part $n-W$ leaves the last station. Service at the first station starts at
\begin{equation}\label{eq:conwip}
  S_1(n) = \max\{D_K(n-W),\, D_1(n-1)\}.
\end{equation}
These equations use only maxima and sums and form the max-plus recursion for the line \citep{Baccelli1992}.

We simulate each CONWIP line at several card levels to estimate how its throughput changes with $W$. The simulator draws the processing times in advance and uses the same draws at every card level for that line (common random numbers). An independent discrete-event model written with the SimPy library reproduces the BAS and CONWIP departure times. For CONWIP lines with unlimited buffers and exponential times, the simulated throughput agrees with exact MVA within simulation noise.

\subsection{Operation-dependent failures}\label{sec:failures}

The recursion describes each station only by the processing times of its parts, so a machine that fails must be described in the same way. The effective process time of an unreliable machine includes the time spent repairing it during an operation. When a machine can fail only while it works on a part, its processing-time distribution can account exactly for the failures \citep{DalleryGershwin1992}.

In the transfer line of \citet{GershwinSchick1983}, all machines have the same deterministic base time of one cycle, and blocking occurs before service. At the start of each cycle, the buffer levels at the end of the preceding cycle determine which machines can work. Machine $i$ needs a part upstream and room in buffer $i$ downstream, whose capacity $N_i$ counts the part on machine $i+1$. If machine $i$ is up and can work, it fails with probability $p_i$ and then produces nothing in that cycle. Failures are \emph{operation dependent}, so a machine cannot fail while starved or blocked. A machine that is down is repaired with probability $r_i$ per cycle and completes its part in the repair cycle. The \emph{efficiency} $e_i=r_i/(r_i+p_i)$ is the fraction of time the machine is up when it is never starved or blocked.

\begin{figure}[t]\centering
\includegraphics{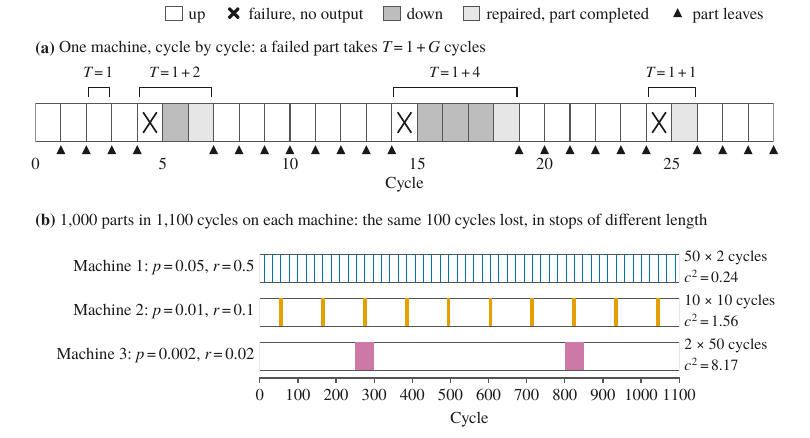}
\caption{Processing times on unreliable machines. (a) A part takes one cycle if the machine remains up and $T=1+G$ cycles if it fails and repairs take $G$ cycles. (b) Three machines of efficiency $10/11$ each lose 100 cycles in 1,100. The first machine stops 50 times for 2 cycles, the second 10 times for 10 cycles and the third twice for 50 cycles. The stops are drawn evenly spaced, each lasting the mean repair time.}\label{fig:failures}
\end{figure}

For the transfer line we index parts by $m$, because the proof in Appendix~\ref{app:proof} uses $n_i$ for buffer levels. Machine $i$ either completes part $m$ on its first attempt or fails on that attempt and completes the part when repaired (Figure~\ref{fig:failures}a). Its effective process time in cycles is
\begin{equation}\label{eq:T}
  T_i(m) = 1 + B_i(m)\, G_i(m),\qquad B_i(m)\sim\mathrm{Bernoulli}(p_i),\quad G_i(m)\sim\mathrm{Geom}(r_i),
\end{equation}
where all variables are independent and the geometric variable takes values in $\{1,2,\dots\}$. The first cycle is the attempt. If it fails, $G_i(m)$ counts the additional cycles up to and including repair.

In the line, the machine may have to wait for a part or for room downstream. Once it starts an operation, only that machine can remove a part from its input buffer or add one to its output buffer. It therefore remains able to work on the part until completion. Successive parts occupy the machine for independent times distributed as in \eqref{eq:T}, just as they would on a reliable machine with this processing-time distribution.

The simulator can therefore use the BBS recursion \eqref{eq:bbs} to generate throughput labels for transfer lines, and the Transformer receives the distribution of $T_i$ as the processing-time distribution of station $i$. DDX and MFM use the original machine and buffer parameters of the same line. Proposition~\ref{prop:ddx} gives the equivalence on which this comparison rests. Its proof is in Appendix~\ref{app:proof}.

\begin{proposition}[A transfer line of unreliable machines behaves as a blocking-before-service line of reliable machines]\label{prop:ddx}
Let a line of $K$ machines follow the model above, start empty with all machines up, have its first machine never starved and its last machine never blocked. Let $D_i(m)$ be the cycle at the end of which machine $i$ completes its $m$-th part, with $D_0(m) = 0$ and $D_i(m) = 0$ for $m \le 0$. Let capacities be $N_i \ge 1$. Then, with $T_i(m)$ distributed as in \eqref{eq:T},
\begin{equation}\label{eq:ddx-bbs}
  D_i(m) = \max\{D_{i-1}(m),\, D_i(m-1),\, D_{i+1}(m-N_i)\} + T_i(m),
\end{equation}
where the last term inside the braces is absent for $i = K$. The line is a BBS max-plus line with capacities $N_i$ and independent processing times distributed as $T_i$, and the two have the same throughput.
\end{proposition}

Equation~\eqref{eq:ddx-bbs} has the form of the BBS recursion \eqref{eq:bbs}, with $T_i(m)$ in place of $\tau_i(n)$. \citet{DalleryGershwin1992} give the recursion for reliable BBS lines and explain how to include operation-dependent failures in the completion time of a part. Proposition~\ref{prop:ddx} applies their result to the transfer line of \citet{GershwinSchick1983} and \citet{Gershwin1994}, with the processing-time distribution \eqref{eq:T} and the buffer capacities $N_i$ of the original line. On 400 transfer lines of 3 to 40 machines, the recursion gave the same departure times as a cycle-by-cycle simulation using the same failure and repair draws.

The distribution of $T_i$ also shows why the mean processing time alone cannot describe an unreliable machine. The geometric repair time has moments $\mathbb{E}[G_i]=1/r_i$ and $\mathbb{E}[G_i^2]=(2-r_i)/r_i^2$. From \eqref{eq:T}, the mean effective process time and its SCV are
\begin{equation}\label{eq:T-moments}
  \mathbb{E}[T_i] = 1 + \frac{p_i}{r_i} = \frac{1}{e_i},\qquad
  c_i^2 = \frac{\mathrm{Var}[T_i]}{\mathbb{E}[T_i]^2} = \frac{p_i\,(2-r_i-p_i)}{(r_i+p_i)^2}.
\end{equation}
The mean depends on efficiency alone. The SCV also depends on how often the machine fails and how long repairs take. Consider three machines with efficiency $e=10/11$ (Figure~\ref{fig:failures}b). The first fails on one part in 20 on average, with a mean repair of 2 cycles ($p=0.05$, $r=0.5$). The second fails on one part in 100, with repairs averaging 10 cycles ($p=0.01$, $r=0.1$), and the third on one part in 500, with repairs averaging 50 cycles ($p=0.002$, $r=0.02$). All three take an average of $\mathbb{E}[T]=1.1$ cycles per part. As failures become rarer and repairs longer, the SCV rises from 0.24 to 1.56 and 8.17.

\subsection{The estimation problem}\label{sec:estimation}

The estimator takes the station distributions $F_i$ in line order, using the distribution of the effective process time for each unreliable machine. It also receives the blocking rule, each buffer capacity and, on CONWIP lines, the card level $W$. Its output $\hat y$ estimates normalised throughput.

The blocking rule is an input of the estimator because a BBS line cannot in general be replaced by a BAS line. When $N_i\ge 2$, a BAS pair with $b_i=N_i-2$ waiting places holds as many parts as the BBS pair, since one more part waits on blocked machine $i$ and one is on machine $i+1$. The two-machine lines then coincide. On longer lines the BAS throughput is at most the BBS throughput \citep{DalleryGershwin1992}.

The estimator learns from examples. Each training example pairs a line description with the value of $y$ measured by simulating that line. A simulation of finite length measures $y$ only up to a sampling error, and another set of random numbers would give a slightly different value. Even an estimator that knew the true throughput would therefore differ from the simulated labels, so we judge its error against the size of this sampling error (Section~\ref{sec:test-sets}). The estimator must also be fast. A design search compares thousands of buffer allocations, and each estimate must take far less time than a simulation of the line.

\section{Model}\label{sec:model}

\begin{figure}[t]\centering
\includegraphics{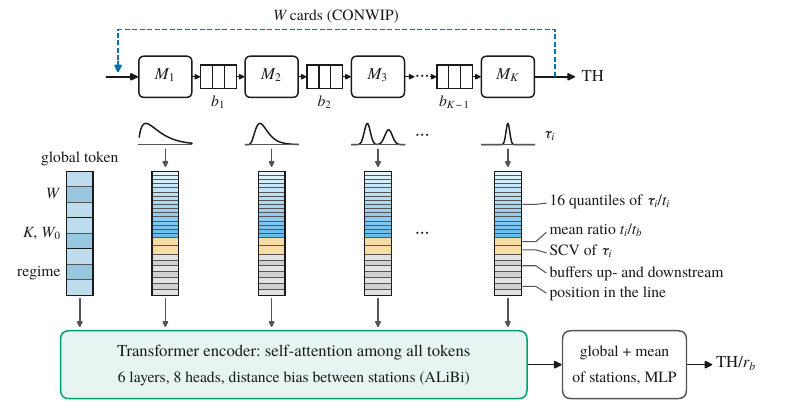}
\caption{Station and global tokens for a serial line. Each station token describes its processing-time distribution, its adjacent buffers and its position. The mean is relative to the bottleneck time $t_b=\max_i t_i$. In the global token, the regime indicates whether cards and finite buffers are present and which blocking rule applies.}\label{fig:schema}
\end{figure}

The Transformer represents a line of $K$ stations by one input vector, or token, per station and one global token for the line (Figure~\ref{fig:schema}). When blocking is frequent, stations with the same mean and variance can give different throughputs because the shapes of their processing-time distributions differ \citep{Kock2008a}. The station token describes this shape by 16 quantiles. It also gives the station mean relative to the bottleneck time $t_b=\max_j t_j$, the SCV, the two adjacent buffers and the position in the line. For station $i$ these 25 components are
\begin{equation}\label{eq:token}
\begin{split}
  x_i = \bigl(&\log(1+q_{i,1}),\, \dots,\, \log(1+q_{i,16}),\; t_i/t_b,\; \log(1+c_i^2),\\
  &\beta_{i-1},\, u_{i-1},\; \beta_i,\, u_i,\; (i-1)/(K-1),\; \mathbf{1}[i=1],\; \mathbf{1}[i=K]\bigr),
\end{split}
\end{equation}
where $q_{i,k}$ is the quantile of $\tau_i/t_i$ at level $(2k-1)/32$, $k=1,\dots,16$, and the indicator $\mathbf{1}[\cdot]$ is one when its condition holds and zero otherwise. For a finite buffer, $\beta_i$ is $\log(1+b_i)$ under BAS or $\log(1+N_i)$ under BBS, and its unlimited-buffer flag $u_i$ is zero. An unlimited buffer has capacity component zero and flag one, as do the buffers before the first station and after the last. The line length, card level and blocking rule enter the global token
\begin{equation}\label{eq:global}
\begin{split}
  g = \bigl(&\log W,\; W/K,\; W/W_0,\; \mathbf{1}[\mathrm{CONWIP}],\\
  &\log K,\; W_0/K,\; \mathbf{1}[\text{finite buffers}],\; \mathbf{1}[\mathrm{BBS}]\bigr),
\end{split}
\end{equation}
where $W_0=\sum_i t_i/t_b$ is the critical work in process of \citet{HoppSpearman2011}, the total mean processing time per part in units of the bottleneck time. On an open line the three card components and the CONWIP flag are zero. All inputs are independent of the unit of time. We compute the relative mean and SCV from each station's distribution, estimate its quantiles from 100,000 independent draws and standardise every component over the training set.

A station can starve its downstream neighbour or block its upstream neighbour. Both effects can propagate from buffer to buffer. In each encoder layer, self-attention allows each station to combine information from the entire line, with a bias that favours nearby stations.

\begin{figure}[!t]\centering
\includegraphics{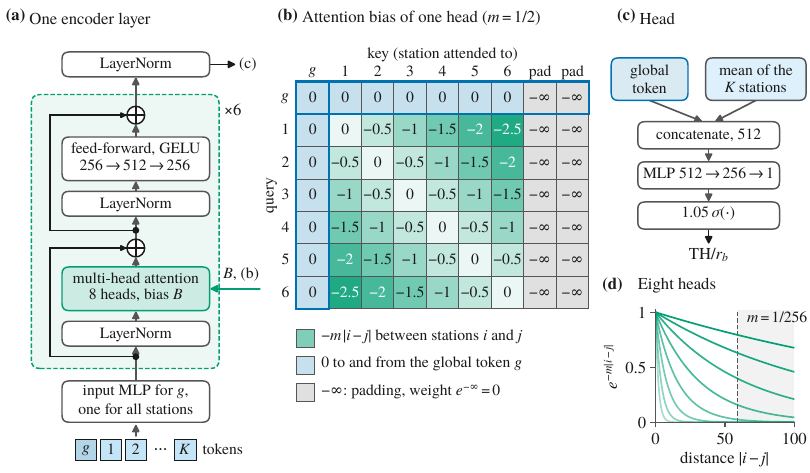}
\caption{The Transformer encoder. (a) One of the six pre-norm layers. (b) Bias in the attention scores for one head ($m=1/2$) and six stations padded to eight slots. The global token is denoted by $g$. (c) The output head combines the global token with the mean of the station representations. (d) Each curve gives the factor $e^{-m|i-j|}$ applied to the unnormalised attention weight for one of the eight heads. Shading marks distances beyond those in the longest training line.}\label{fig:architettura}
\end{figure}

A shared network maps each station token to a vector of 256 values, and a separate network maps the global token to a vector of the same size. All tokens pass through the same encoder layers, so the number of weights is independent of $K$. The encoder has six layers of this width, each with eight attention heads and with normalisation before each sublayer (pre-norm, Figure~\ref{fig:architettura}a). Each layer ends with a feed-forward network of widths $256\to512\to256$ with a Gaussian error linear unit (GELU) activation. The model has 3.44\,M parameters.

Let $z_i$ be the normalised representation of station $i$ entering the attention layer. Head $h$ assigns station $j$ the score
\begin{equation}\label{eq:alibi}
  s^{(h)}_{ij} = \frac{(W^{(h)}_Q z_i)^\top (W^{(h)}_K z_j)}{\sqrt{d_h}} - m_h\,|i-j|,\qquad m_h = 2^{-h},\quad h = 1,\dots,8,
\end{equation}
where the first term, the content score, compares the two stations through the learned query and key projections $W_Q^{(h)}$ and $W_K^{(h)}$. Each head has width $d_h=32$, and $m_h$ sets its distance penalty. A softmax over $j$ turns the scores into positive weights that sum to one. Padded slots, which let lines of different lengths share a batch, receive zero weight. The linear distance bias (Attention with Linear Biases, or ALiBi, \citealt{Press2022}) is zero for attention to or from the global token (Figure~\ref{fig:architettura}b). At equal content scores the nearer station receives more weight, but a higher score can outweigh the distance penalty.

On lines longer than those used in training, the penalty between two stations at a given distance stays the same (Figure~\ref{fig:architettura}d). The value of $\log K$ exceeds its training range and neighbouring stations lie closer on the relative position scale $(i-1)/(K-1)$.

After the encoder, a multilayer perceptron (MLP) $f$ with two layers combines the final global representation $z_0$ with the mean station representation $\bar z$. Scaling the logistic function $\sigma$ by 1.05 allows for labels slightly above 1 due to sampling noise near the bottleneck rate. The training loss $L$ is the mean absolute relative error in batch $\mathcal{B}$, which we report in percent as the MAPE. The estimate and loss are\nopagebreak
\begin{align}
  \hat y &= 1.05\,\sigma\bigl(f(z_0, \bar z)\bigr),\label{eq:head}\\
  L &= \frac{1}{|\mathcal{B}|}\sum_{\ell\in\mathcal{B}} \bigl|\hat y_\ell / y_\ell - 1\bigr|.\label{eq:loss}
\end{align}


\section{Results}\label{sec:results}

\subsection{Experimental methodology}\label{sec:data}

\subsubsection{Training lines}\label{sec:training-lines}

The model can be expected to be accurate only on the kinds of line it has seen, so the training lines cover the line types of Section~\ref{sec:problem} over a range of lengths. The training lines form four groups. After the general lines of the first group, the other three add in turn machine failures and BBS, longer lines and lines with a common base time, and transfer lines with small buffers and long repairs. 

The first group contains one million \emph{general lines}. Their machines are reliable, and each station has its own processing-time distribution. Line lengths from 2 to 40 stations are equally likely. Each line draws one to four distribution families. Each station takes a family from that pool and draws its own parameters. The families are gamma (SCV 0.02--2.5), Erlang, exponential, lognormal, Weibull, deterministic, bimodal mixtures, discrete distributions on three to eight values and uniform. The mean time at the bottleneck is 5--50~min. On 25\% of the lines every station has that mean. Of the lines in this group, 40\% use CONWIP with unlimited buffers, 30\% use open BAS and 30\% use CONWIP with BAS buffers. Finite buffers have 0--10 waiting places.

In the second group, machines can fail and the blocking rules include BBS. Of its 600,000 lines of 2--40 stations, 45\% use BBS. Finite buffers have up to 40 places. On 30\% of the lines every station follows the failure model of Section~\ref{sec:failures}. On the remaining lines each station can draw either that model or a general distribution. For an unreliable machine the repair probability is 0.01--0.5, the failure probability is 0.002--0.2 and the efficiency is at least 0.6.

The third group extends the range to 2--60 stations. All 500,000 lines follow the buffer capacity rules of the second group, and 60\% follow its other sampling rules as well. On the remaining 40\%, every machine follows the failure model and shares the same deterministic base time $c$, drawn log-uniformly between 2 and 8~min. Multiplying the duration in cycles in \eqref{eq:T} by $c$ gives the effective process time in minutes. Among these common-base-time lines, 55\% are BBS transfer lines and 25\% are open BAS lines. The remaining 20\% use CONWIP, split equally between unlimited and BAS buffers.

Each line with a common base time draws a reference repair probability $r_0$ log-uniformly in 0.01--0.5 and a reference efficiency $e_0$ uniformly in 0.6--0.98. On 35\% of these lines every machine takes the reference values and every buffer has the same capacity. On the remaining lines with a common base time, each machine's repair probability stays within a factor of two of $r_0$ and within 0.01--0.5. Its efficiency differs from $e_0$ by $-0.08$ to $+0.05$ and stays within 0.6--0.99. The repair probability and efficiency determine the failure probability, $p_i=r_i(1-e_i)/e_i$.

The fourth group contains 40,000 transfer lines of 2--60 machines with small buffers and long repairs. The base time $c$ and the variation between machines follow the rules of the third group. Here the reference repair probability $r_0$ is log-uniform in 0.01--0.06 and the reference efficiency $e_0$ is uniform in 0.88--0.97. Half the lines have one common buffer capacity drawn from 1--3 places. On the others each buffer has an independently drawn capacity of 1--4 places.

For all four groups the simulator of Section~\ref{sec:sim} averages five replications per throughput label, each with a 720~h warm-up followed by a 33,336~h measurement window. Lines containing a uniform distribution are set aside to test a family absent from training, and 10\% of the remaining lines are reserved for validation. Training also includes 238 of the 286 combinations of gamma shape and line length in the balanced CONWIP grid of \citet{Vespoli2023}, simulated with 20 replications. The remaining 48 combinations test accuracy on the grid of that study. Each generated CONWIP line contributes a sample at each of two or three card levels, drawn as $W=\max(1,\mathrm{round}(\rho W_0))$ with $\rho$ log-uniform from 0.1 to 3. In all, the training set contains 2,919,012 samples from 1,721,926 lines.

\subsubsection{Models and training protocol}\label{sec:training-protocol}

We denote the Transformer trained on the full training set by M. The ablations use a reference Transformer, M$_\mathrm{gen}$, with the same architecture. It trains only on the first group and the 238 training combinations of the gamma grid, without BBS lines or machines that fail. To find which inputs and encoder components of Section~\ref{sec:model} contribute to accuracy on general lines, six ablations of M$_\mathrm{gen}$, trained on the same lines, each remove or replace one of them.

(i) Removing the position features and the distance bias makes the estimate invariant to permutations of the station tokens. Each token still includes the buffers on either side of its station. 

(ii) Removing self-attention leaves a Deep Sets model \citep{Zaheer2017} with 1.85\,M parameters in use. The global token is added to each station token, and the remaining blocks process the stations independently before their outputs are combined.

(iii) A bidirectional LSTM (BiLSTM) with two layers of width 256 (3.03\,M parameters) processes the station tokens in line order in both directions. The global token is added to each station token, and the output head combines the global token with the mean of the LSTM outputs. 

(iv) A graph neural network (GNN) \citep{Gilmer2017} updates each station from its own state and those of its neighbours, with separate weights for the upstream and downstream directions. The GNN has six layers of width 256 (3.43\,M parameters), so each station receives information from up to six stations on either side. As in the LSTM, the global token is added to each station and the output head combines it with the mean station state. In a second version, GNN+m (4.42\,M parameters), the global token initialises the master node of \citet{Gilmer2017}. This node exchanges information with every station, and its final state and the mean station state feed the output head.

(v) An MLP with three layers of width 256 (0.14\,M parameters) estimates throughput from 16 line summaries. Six describe cards, line length and buffer rules, four summarise SCVs, three summarise relative means and three summarise buffer capacities. 

(vi) Removing the quantiles tests how much the distribution shape adds to the relative mean and SCV. The token retains both quantities, the buffer components and the position features. A second version keeps 8 quantiles at levels $3/32,7/32,\dots,31/32$.

Errors on lines longer than those in training could depend on the range of training lengths or on the size of the model. Two control Transformers test the effect of model size when training is restricted to short lines. They have 3.44\,M and 17.9\,M parameters and train like M$_\mathrm{gen}$ on a separate set of one million lines of 5--20 stations. A wider version of ablation (ii), with 3.49\,M parameters in use, tests whether increasing the size of the encoder without attention compensates for removing attention.

All models use AdamW with weight decay 0.01 and a one-cycle learning-rate schedule. The peak rate is $5\cdot10^{-4}$ for the encoders, except for the larger short-line control ($3\cdot10^{-4}$), and $10^{-3}$ for the MLP. Each batch contains 512 samples. Training runs on one NVIDIA V100 GPU, with mixed precision for the encoders. For each training run we keep the checkpoint with the lowest MAPE on a fixed sample of validation lines.

M trains for 360,000 steps. M$_\mathrm{gen}$ and its ablations train for 240,000 steps, except for the MLP (60,000). M, M$_\mathrm{gen}$ and ablations (iii), (iv) and (vi) each have two independent training runs. We report their mean MAPE. Ablations (i), (ii) and (v) use one run each. For design studies we average the two predictions of M for each line and call the result the ensemble.

\subsubsection{Test sets and simulation noise}\label{sec:test-sets}

Independent samples of general lines test accuracy within and beyond the training lengths. Three sets cover 2--4, 5--20 and 21--40 stations, all within the general training range. Two further sets cover 41--80 and 81--100 stations. The general lines of 2--40 stations containing a uniform distribution form a separate test of an unseen shape at low variability, since each uniform distribution used here has SCV below $1/3$.

Two test sets of mixed lines, which combine reliable and unreliable machines, exclude the uniform family. The first contains 2,763 lines of 2--40 stations drawn like those in the second training group, with BBS among the blocking rules. The second contains 3,795 lines of 2--80 stations and follows the third group, including lines with a common base time. A set of 1,000 transfer lines of 2--60 stations follows the fourth group's sampling rules.

Section~\ref{sec:line} noted that moving a slow station can change throughput. A paired test isolates the effect of moving the bottleneck. Each line has 6--12 stations. The bottleneck occupies six evenly spaced positions from first to last, while the other stations keep their order. All positions share the same random numbers, and each later position is compared with the first. Both the 500 CONWIP lines with unlimited buffers and the 500 BAS lines draw their stations from the general families. A further 500 CONWIP lines with unlimited buffers and exponential times provide a control, since their throughput is independent of station order.

The test labels for these sets average 20 replications. Each replication starts from an empty line, and on slow lines the warm-up may not remove the effect of this start. The slowest lines have a bottleneck mean of 50~min, so the standard warm-up of 720~h allows time for about 860 parts at the bottleneck rate. Among the mixed lines, the 150 expected to take longest to fill are identified from their bottleneck time, total buffer capacity and longest mean repair time. Extending the warm-up to 7,200~h with the same window and seeds left the labels of the slowest general lines practically unchanged (an average change of $+0.002\%$) and raised those of the slowest mixed lines by 0.17\%. On these slowest mixed lines the MAPE of M is 0.35\% against either set of labels. Its mean signed error changes from $+0.07\%$ with the standard warm-up to $-0.09\%$ with the longer one.

Even an exact throughput prediction differs from a simulated label $y$ because the label has sampling error. If that error is approximately normal with standard error $\mathrm{se}$, the expected absolute relative difference is approximately $\sqrt{2/\pi}\,\mathrm{se}/y$. Its mean over a test set is the \emph{noise floor} against which we compare the MAPE in Table~\ref{tab:main}. The mixed sets have a higher floor because long repairs make throughput over a finite window more variable.

\subsubsection{Analytical methods and transfer-line grids}\label{sec:analytical-grids}

Where an analytical method exists for a type of line, we compare M with it. For CONWIP with unlimited buffers we use the approximate MVA of \citet{HoppSpearman2011}. For open BAS lines we use the decomposition of \citet{Bierbooms2013}, with SCV lower bounds of 0.1 for processing times and 0.2 for the time the last buffer place stays occupied. Our implementation conditions the probability that an arrival fills the buffer on the previous arrival having left room. On the 800-line validation grid, this conditioning lowers the mean error of our implementation from 6.2\% to 0.75\%, while \citet{Bierbooms2013} report 2.56\%. Iteration stops when the sum of absolute changes in block throughputs falls below $2\cdot10^{-5}$ times their mean or after 400 iterations. On the BAS test lines, 80 of 2,803 runs stopped at 400 iterations and are included at their last estimate. Excluding these runs changes the mean errors by less than 0.01 percentage points.

For transfer lines we use DDX and MFM. Our DDX implementation reproduces all 18 approximate throughputs in Tables~III and~IV of \citet{Gershwin1987} to four decimal places. MFM uses the decomposition equations of \citet{TolioMatta1998}, as restated by \citet{GershwinWerner2007}. Both decompositions solve each two-machine block in closed form, DDX with the solution of \citet{Gershwin1994} and MFM with that of \citet{Tolio2002}. For buffer capacities below three, which these solutions do not cover, the block is solved exactly from its few states. Our MFM implementation reproduces the two-machine throughput of \citet{Tolio2002} and the three values in Table~1 of \citet{TolioMatta1998} within $2\cdot10^{-4}$, using 0.084 for the repair probability printed as 0.840 for line A. When all machines have the same repair probability, the failure modes merge and MFM gives the DDX estimate. Both decompositions stop when parameter changes fall below $10^{-6}$ and the block throughputs agree within $10^{-5}$.

A lattice grid compares the methods at standard parameter values. It crosses machine counts $K\in\{3,5,10,20,40\}$, repair probabilities $r\in\{0.02,0.05,0.1,0.2\}$, efficiencies $e\in\{0.8,0.9,0.95\}$ and buffer capacities $N\in\{2,3,5,10,20\}$. Each combination gives two lines, for 600 in all. One uses the same parameters throughout. In the other, repair probabilities and capacities vary within a factor of two of their reference values, and efficiencies by $-0.05$ to $+0.04$.

A separate grid of 98 three-machine lines tests efficiencies below the training range by varying $p_2\in\{0.05,0.15,\dots,0.65\}$ and $p_3\in\{0.05,0.10,\dots,0.70\}$ with $r_i=0.2$, $p_1=0.05$ and $N_1=N_2=5$.

A random grid of 500 transfer lines gives the main comparison with DDX and MFM (Table~\ref{tab:baselines}). A separate generator with its own seeds draws $K$ uniformly from 3 to 80. Each line draws a reference repair probability $r_0$ log-uniformly in 0.01--0.4 and a reference efficiency $e_0$ uniformly in 0.75--0.97. Its reference capacity $N_0$ is drawn log-uniformly in 2--30 and rounded to the nearest integer. With equal probability a line uses these reference values throughout or varies them as on the lattice grid. Lines of 61--80 machines exceed the training lengths, and some shorter lines have repair probabilities or capacities outside the training ranges. The averages include the last estimate from one run of each decomposition that had not converged after 2,000 iterations.

On the transfer-line grids the reference throughput comes from the equivalent BBS simulation with processing times~\eqref{eq:T} (Proposition~\ref{prop:ddx}). Each of three replications simulates two million parts and discards the first 10\% as warm-up. The resulting noise floor is about 0.07\%.

\subsection{Accuracy and line length}\label{sec:accuracy}
The general test sets show how accurately M estimates throughput as line length increases. Up to 40 stations, the MAPE of M is about 0.06\%, less than twice the noise floor in each class (Table~\ref{tab:main}).

\begin{table}[!ht]\centering\footnotesize
\caption{MAPE (\%) of the final Transformer M, the reference Transformer M$_\mathrm{gen}$ and ablations (i)--(vi) on unseen lines. The five general sets contain 5,556, 17,760, 17,660, 5,332 and 2,638 samples in order of length. The floor measures simulation noise (Section~\ref{sec:test-sets}). M$_\mathrm{gen}$ and its ablations train on general lines and the gamma grid, all with at most 40 stations (Section~\ref{sec:training-lines}).}\label{tab:main}
\setlength{\tabcolsep}{2.5pt}
\begin{tabular}{lrrrrrrrrrrr}
\toprule
 & & & & & (i) & (ii) & (iii) & (iv) & (iv) & (v) & (vi)\\
Test set & $K$ & Floor & M & M$_\mathrm{gen}$ & No & No & BiLSTM & GNN & GNN & MLP & No\\
 &  &  &  &  & pos. & attn. &  &  & +m & summ. & quant.\\
\midrule
\multirow{5}{*}{general lines} & 2--4 & 0.035 & 0.061 & 0.061 & 0.128 & 0.102 & 0.066 & 0.068 & 0.068 & 0.595 & 0.348\\
 & 5--20 & 0.033 & 0.056 & 0.057 & 0.362 & 0.289 & 0.057 & 0.066 & 0.060 & 0.917 & 0.240\\
 & 21--40 & 0.031 & 0.054 & 0.056 & 0.554 & 0.474 & 0.054 & 0.071 & 0.058 & 0.983 & 0.233\\
 & 41--80 & 0.029 & 0.077 & 0.085 & 0.671 & 0.644 & 0.136 & 0.260 & 0.102 & 1.271 & 0.291\\
 & 81--100 & 0.028 & 0.137 & 0.165 & 0.923 & 0.989 & 0.371 & 1.549 & 0.281 & 2.686 & 0.376\\
held-out family$^a$ & 2--40 & 0.027 & 0.064 & 0.056 & 0.404 & 0.362 & 0.059 & 0.072 & 0.063 & 0.908 & 0.243\\
grid of \citet{Vespoli2023}$^b$ & 5--15 & 0.022 & 0.025 & 0.026 & 0.051 & 0.031 & 0.025 & 0.025 & 0.026 & 0.073 & 0.029\\
\midrule
mixed, BBS, failures & 2--40 & 0.156 & 0.231 & -- & -- & -- & -- & -- & -- & -- & --\\
mixed, common base time & 2--80 & 0.137 & 0.206 & -- & -- & -- & -- & -- & -- & -- & --\\
transfer, small buffers & 2--60 & 0.148 & 0.172 & -- & -- & -- & -- & -- & -- & -- & --\\
\bottomrule
\multicolumn{12}{p{0.95\linewidth}}{\footnotesize $^a$ General lines of 2--40 stations containing the uniform family, pooled here and excluded from the three length classes above. $^b$ The 48 of the 286 combinations held out from training.}
\end{tabular}
\end{table}

\begin{figure}[!htb]\centering
\includegraphics{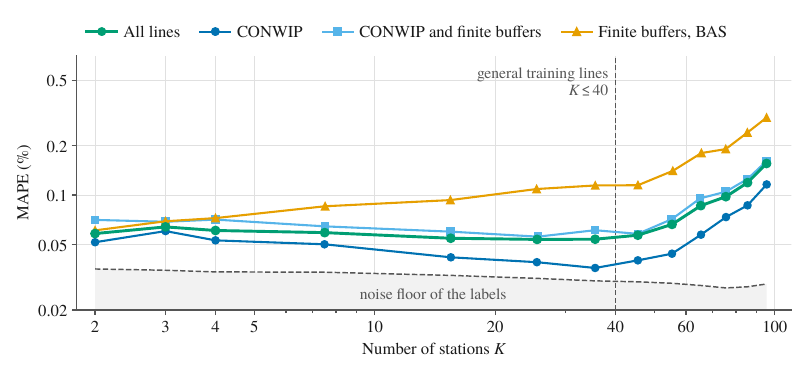}
\caption{MAPE of M on the five general test sets of Table~\ref{tab:main} (48,946 samples), averaged over two training runs. Points show errors for all lines and for each combination of cards and blocking rule at the mean number of stations in each length class. The shortest classes cover two, three, four and 5--10 stations, followed by classes of ten stations each. The shading gives the noise floor and the dashed line marks the longest general training line (40 stations). Training lines with failures extend to 60 stations.}\label{fig:errK}
\end{figure}

Within this range the error falls with length on CONWIP lines and rises on BAS lines (Figure~\ref{fig:errK}). On BAS lines of 21--40 stations it reaches 0.11\%, about 2.8 times the noise floor.

M, which also trains on lines with failures and BBS, is as accurate as M$_\mathrm{gen}$ on the three general sets within the training range. On general lines of 5--20 stations the two training runs of M give MAPEs of 0.057\% and 0.056\%. Averaging their predictions reduces the MAPE to 0.052\%.

On general lines containing a uniform distribution, the family held out of training, the MAPE is 0.064\%. It is close to that of the other general lines but more than twice the noise floor of this set, which is lower than theirs (Table~\ref{tab:main}).

Beyond 40 stations the error grows on general lines (Figure~\ref{fig:errK}). Within the 41--80 set, the MAPE of M is 0.062\% at 41--60 stations, lengths that the training lines with failures still reach, and 0.092\% at 61--80, beyond every training line. The range of training lengths matters more than the size of the model. At 71--80 stations the smaller control Transformer, trained on lines of 5--20 stations, has a MAPE of 3.8\%, compared with 0.11\% for M$_\mathrm{gen}$ (one training run), and the larger control gives no improvement.

Averaged over the two training runs, the 95th percentiles of the absolute percentage error on single lines range from 0.16\% to 0.39\% on the general sets and from 0.46\% to 0.69\% on the mixed sets and the transfer lines with small buffers. The largest error on a single line is 3.4\%, on a general line of 5--20 stations, and no prediction exceeds the bottleneck rate by more than 0.05\%.

\begin{figure}[!htb]\centering
\includegraphics{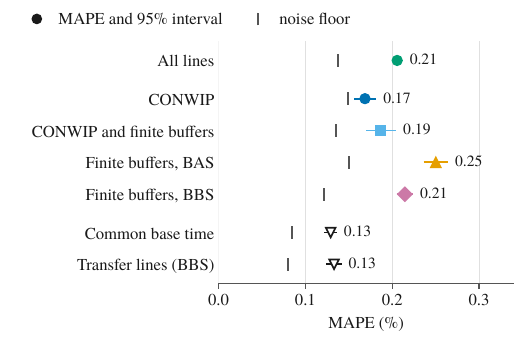}
\caption{MAPE of M on the mixed set of 2--80 stations (3,795 lines, 5,097 samples). Below the results by card and buffer rule, the last two rows show all lines with a common base time and the transfer lines among them (BBS). Markers give the mean over two training runs and ticks mark the noise floor. The 95\% intervals come from bootstrap resampling of lines.}\label{fig:modes}
\end{figure}

On the two mixed sets the MAPE is about 0.2\%, roughly 1.5 times their own noise floor and three to four times the error on general lines within the training range. On the transfer lines with small buffers it is 0.17\%, close to their noise floor of 0.15\%. On the mixed set of 2--80 stations, the error is highest on open BAS lines and lowest on lines with a common base time (Figure~\ref{fig:modes}).

\FloatBarrier

\subsection{Station inputs and encoders}\label{sec:quantiles}
\subsubsection{Ablations}
\label{sec:interaction} 
\begin{figure}[!t]\centering
\includegraphics{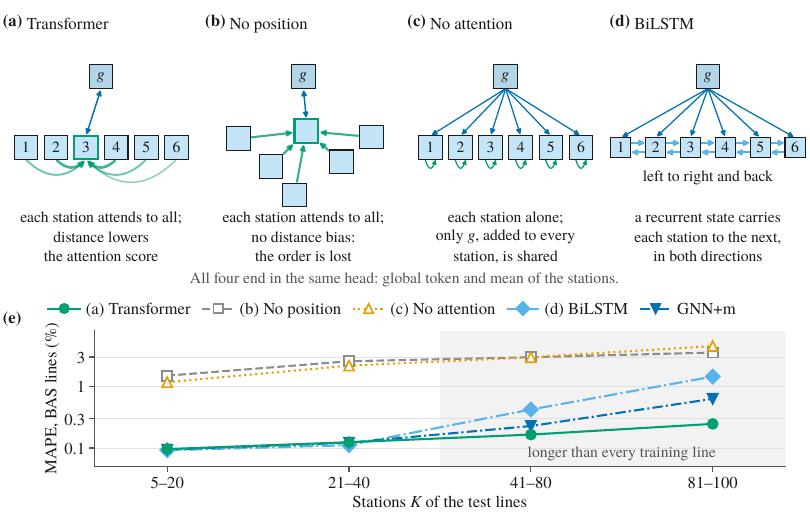}
\caption{Encoders with the same station tokens and output head. In (a) the widths of the arrows into station~3 illustrate the distance bias. Panels (b)--(d) show the encoders without position (i), without attention (ii) and with a bidirectional LSTM (iii). Panel (e) compares these encoders and GNN+m (iv) on BAS lines. The GNN without a master node is not shown because its errors on the longest lines exceed the vertical scale. Shading marks lengths beyond the training maximum of 40 stations.}\label{fig:varianti}
\end{figure}

Each ablation of M$_\mathrm{gen}$ removes one input or component, so its loss of accuracy measures what that part contributes. Ablation (i) removes station positions and the distance bias, so that the encoder has no information about order beyond the buffers in each token. On BAS lines of 5--20 stations its error is more than ten times that of M$_\mathrm{gen}$ (Figure~\ref{fig:varianti}e). On CONWIP lines with unlimited buffers it increases less than threefold.

Ablation (ii) encodes each station independently of the others. Removing these interactions has much the same effect as removing position on lines of 5--20 stations. The loss of accuracy is greatest on open BAS lines. Even when widened to match the parameter count of the Transformer, the model without attention has a MAPE of 1.04\% on those BAS lines, about ten times that of M$_\mathrm{gen}$ (one training run).

With the same station tokens as M$_\mathrm{gen}$, the bidirectional LSTM (iii) matches its accuracy within the training lengths, including on BAS lines. At 81--100 stations, the LSTM remains close to M$_\mathrm{gen}$ on CONWIP lines, while on BAS lines its error is about six times as large for both training runs (Figure~\ref{fig:varianti}e).

The graph networks (iv) have slightly higher errors than M$_\mathrm{gen}$ within the training lengths (Table~\ref{tab:main}). On general lines of 81--100 stations, the two training runs of the GNN without a master node give MAPEs of 0.95\% and 2.15\%. On BAS lines alone its MAPE reaches 10.1\%, while on CONWIP lines it remains close to M$_\mathrm{gen}$. Adding the master node reduces the BAS error by more than an order of magnitude. A possible reason for the differences on long BAS lines, observed in two training runs per model, is the way each encoder links distant stations. The Transformer applies the same distance bias at every length, the LSTM passes information through each intervening station, and the GNN without a master node can reach only six stations on either side.

Replacing station tokens with 16 summary statistics for the whole line gives the MLP (v) the largest error on every set tested (Table~\ref{tab:main}). Ablation (vi) retains the station tokens but describes processing times by their relative mean and SCV alone. On general lines of 5--20 stations its MAPE is about four times that of M$_\mathrm{gen}$ (Table~\ref{tab:main}), with a larger difference on BAS lines. With eight quantiles the MAPE on general lines of 5--20 stations is 0.059\%, compared with 0.057\% with sixteen under the same training conditions. The difference is negligible on CONWIP lines and comes from BAS lines (0.108\% with eight quantiles and 0.096\% with sixteen).

The benefit of quantiles depends on the processing-time distributions. On lines of 5--40 stations where every SCV is below 0.1, the models with and without quantiles have nearly equal errors. When at least one SCV exceeds 0.5, the error without quantiles is about four to five times as large, because such distributions can share the mean and SCV and still differ in shape. On the grid of \citet{Vespoli2023}, every station has a gamma distribution, whose mean and SCV determine its shape, and the two models have nearly equal errors (Table~\ref{tab:main}).

\subsubsection{Station order}\label{sec:order}
Moving the bottleneck while the other stations keep their order isolates one effect of position. The paired simulations of Section~\ref{sec:test-sets} use common random numbers at all bottleneck positions. On CONWIP lines with unlimited buffers, moving the bottleneck from the first station changes throughput by 0.076\% on average in absolute value. The change is small, but in about half the pairs its 95\% confidence interval excludes zero. In the exponential control, where order cannot matter, this happens in about 4\% of the pairs, close to the 5\% expected by chance.

On BAS lines the mean absolute change is 3.5\%, and a bottleneck at either end gives about 1.4\% more throughput on average than one in the middle. Because reversing the entire sequence of stations and buffers preserves throughput \citep{Muth1979,Yamazaki1985}, a line with its bottleneck first behaves like its reverse with the bottleneck last. For four single-server stages without waiting spaces, \citet{Yamazaki1992} prove that placing a stochastically slower station at either end maximises throughput, and our paired lines show the same advantage on average with buffers of 0--10 places.

\begin{figure}[!htb]\centering
\includegraphics{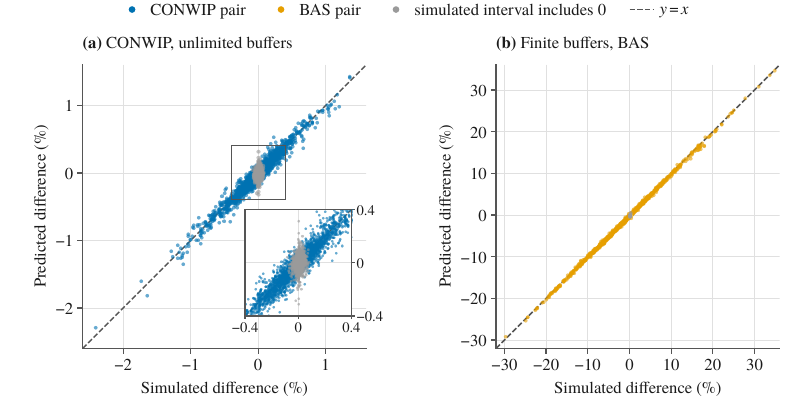}
\caption{Throughput differences predicted by M$_\mathrm{gen}$ against simulated differences when the bottleneck moves from the first station to one of five other positions. Panel (a) shows 7,500 CONWIP pairs with unlimited buffers and three card levels per line, with an enlargement near zero. Panel (b) shows 2,500 BAS pairs. Grey points have a 95\% interval for the simulated difference that includes zero. The dashed line marks $y=x$.}\label{fig:testbn}
\end{figure}

M$_\mathrm{gen}$ reproduces these differences (Figure~\ref{fig:testbn}). Its predicted differences have a correlation with the simulated ones of 0.97 on CONWIP lines and 0.9996 on BAS lines (one training run). With unlimited buffers, ablation (i) receives the same set of tokens at every bottleneck position and predicts zero change. With finite buffers the tokens record the buffers adjacent to each station, so moving the bottleneck can change the prediction, and its correlation with simulation is 0.87, compared with 0.9996 for M$_\mathrm{gen}$.

\subsection{Comparison with analytical methods}\label{sec:analytic}
How closely M and the analytical methods agree with simulation depends on the type of line. On CONWIP lines of 5--40 stations with unlimited buffers, approximate MVA gives a MAPE between 5\% and 6\%, against about 0.04\% for M (Table~\ref{tab:baselines}).

\begin{table}[!ht]\centering\footnotesize
\caption{MAPE (\%) on the same lines for the Transformer and the analytical methods. The upper rows compare M with approximate MVA on CONWIP lines with unlimited buffers and with the BAS decomposition on up to 1,000 randomly selected BAS lines per set. The transfer lines follow Section~\ref{sec:analytical-grids}. In the spread rows machine parameters vary along each line.}\label{tab:baselines}
\begin{tabular}{llrrr}
\toprule
Lines & Method & Method & MFM & Transformer (M)\\
 & & MAPE & MAPE & MAPE\\
\midrule
CONWIP, $K$ 5--20 & approximate MVA & 5.42 & -- & 0.045\\
CONWIP, $K$ 21--40 & approximate MVA & 5.68 & -- & 0.038\\
BAS, $K$ 2--4 & decomposition & 0.65 & -- & 0.067\\
BAS, $K$ 5--20 & decomposition & 1.25 & -- & 0.093\\
BAS, $K$ 21--40 & decomposition & 1.63 & -- & 0.112\\
\midrule
\multicolumn{5}{l}{Transfer lines, lattice grid (600 lines)}\\
\quad $K = 3$ & DDX & 0.11 & 0.10 & 0.102\\
\quad $K = 5$ & DDX & 0.44 & 0.39 & 0.102\\
\quad $K = 10$ & DDX & 1.42 & 1.26 & 0.109\\
\quad $K = 20$ & DDX & 3.29 & 3.11 & 0.154\\
\quad $K = 40$ & DDX & 5.48 & 5.03 & 0.189\\
\quad spread (300 lines) & DDX & 2.11 & 1.78 & 0.178\\
\quad all & DDX & 2.15 & 1.98 & 0.131\\
\midrule
three-machine grid, $K = 3$ (98 lines)$^a$ & DDX & 0.04 & 0.04 & 0.204\\
\midrule
\multicolumn{5}{l}{Transfer lines, held-out random grid (500 lines)}\\
\quad $K$ 3--5 & DDX & 0.28 & 0.26 & 0.122\\
\quad $K$ 6--10 & DDX & 0.91 & 0.81 & 0.123\\
\quad $K$ 11--20 & DDX & 2.35 & 2.02 & 0.137\\
\quad $K$ 21--40 & DDX & 4.36 & 4.03 & 0.138\\
\quad $K$ 41--60 & DDX & 6.02 & 5.24 & 0.199\\
\quad $K$ 61--80$^a$ & DDX & 6.46 & 5.51 & 0.170\\
\quad spread (254 lines) & DDX & 4.79 & 3.66 & 0.237\\
\quad all & DDX & 4.70 & 4.12 & 0.161\\
\bottomrule
\multicolumn{5}{p{0.95\linewidth}}{\footnotesize $^a$ Classes beyond the training range of the Transformer in $K$ or efficiency. Some lines of other classes also have capacities or repair probabilities outside it.}
\end{tabular}
\end{table}

The BAS decomposition describes each station by its mean and SCV alone. Its MAPE grows with length from 0.65\% to 1.63\%, while that of M stays close to 0.1\% over the BAS sets of 2--40 stations (Table~\ref{tab:baselines}).

\begin{figure}[!t]\centering
\includegraphics{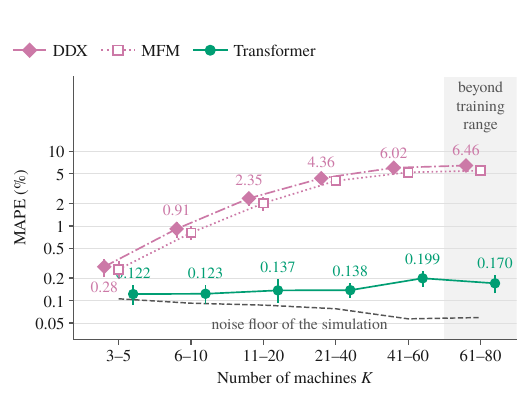}
\caption{MAPE of DDX, MFM and the Transformer by number of machines $K$ on the random grid. The 95\% bootstrap intervals use the lines in each length class ($n$ = 21, 37, 51, 131, 138, 122 in increasing order of length). The Transformer values are means over two training runs. The dashed line marks the simulation noise floor and the shading marks lengths beyond the training range.}\label{fig:ddxk}
\end{figure}

\begin{figure}[!t]\centering
\includegraphics{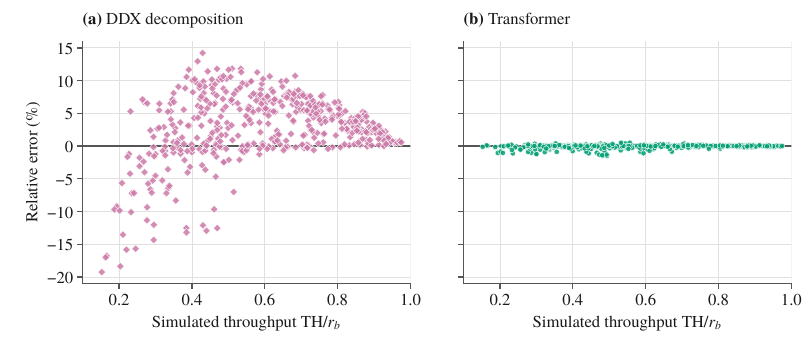}
\caption{Signed relative error against simulated normalised throughput on the 500 lines of the random grid for (a) DDX and (b) the Transformer ensemble, which averages the predictions of the two training runs. Both panels use the same vertical scale.}\label{fig:ddxscatter}
\end{figure}

\phantomsection\label{sec:ddx}On the random grid of transfer lines (Section~\ref{sec:analytical-grids}), the MAPE is 0.161\% for M, 4.12\% for MFM and 4.70\% for DDX (Table~\ref{tab:baselines}). For M the MAPE stays between 0.12\% and 0.20\% in every length class, including lines of 61--80 machines beyond its training range (Figure~\ref{fig:ddxk}). The hardest lines for M are those with a reference capacity $N_0$ of two or three parts, where its MAPE is 0.38\%, compared with 5.00\% for DDX. On the random grid the ensemble has a MAPE of 0.156\% and is more accurate than DDX on 96\% of the lines (Figure~\ref{fig:ddxscatter}).

On both the random grid and the lattice grid, the errors of the two decompositions increase with line length. MFM, which retains separate failure modes for the other machines, has a lower MAPE than DDX on lines whose machines differ. The length dependence also appears in Tables~III and~IV of \citet{Gershwin1987}. His approximation is within 0.5\% of simulation at four machines and exceeds it by 3.6\% and 5.7\% in his two cases with 20 machines.

At three machines on the lattice grid, all three methods have errors near 0.1\%. On the separate three-machine grid, nearly every line has a machine with efficiency below 0.6, outside the training range. Because all three machines share one repair probability, DDX and MFM coincide there, with a MAPE of 0.04\% against 0.204\% for M (Table~\ref{tab:baselines}).

To see what the transfer lines in the training data contribute, we also evaluate M$_\mathrm{gen}$, which trains without them, on the lattice grid. We supply it with the effective process times \eqref{eq:T} and with BAS capacities $b_i=N_i-2$ (Section~\ref{sec:estimation}). Its two training runs give MAPEs of 11\% and 12\%. Part of this error comes from the conversion itself, because the BAS line has lower throughput than the BBS line. The lattice lines also lie outside the training data of M$_\mathrm{gen}$, which contain no processing times with repairs and no finite buffers of more than 10 places.

A last comparison uses three published three-machine transfer lines, cases 4--6 of \citet{Adwan2026}. For each case we computed the reference throughput from the Markov chain using the machine and buffer parameters in their Table~1. We use the chain values as reference, and simulation of the equivalent BBS lines (10 replications of 2 million parts) reproduces them within 0.06\%. For case~6 the chain gives 0.7937 parts per cycle, lower than the 0.797 that \citet{Adwan2026} report as exact. Across the three cases the largest absolute percentage errors against the chain are 0.06\% for the Transformer, 0.08\% for DDX and 0.04\% for MFM. For the gradient-boosted trees and the LSTM of \citet{Adwan2026}, the corresponding maxima computed from their published predictions are 2.27\% and 24.72\%.


\section{Application: buffers and repairs for a camshaft line}\label{sec:buffer}

A designer can raise the output of a camshaft machining line by adding buffer places or by shortening repairs on selected machines. For each number of machines improved, the smallest capacity that meets a throughput target \citep{HuMeerkov2006} lets the designer weigh the cost of space against that of repairs \citep{GershwinSchor2000,Demir2014}.

The application is based on a line of ten operations in an automotive engine plant. From operator logs, \citet{Chiang2001} estimated machine efficiencies of 0.90--0.99 and processing rates of 0.67--1.09 parts per minute, with exponential up- and downtimes. The nine buffers held 10--41 parts. To adapt the line to the failure model of Section~\ref{sec:failures}, we assume that a machine can fail only while it works and retain its efficiency and mean downtime (20--50~min). We take each reported buffer size as the capacity $N_i$, including the part on the downstream machine, and cap it at 40, the largest capacity in the training data. With the original cycle times, simulation of the BBS line with repairs included in the processing times (Section~\ref{sec:failures}) gives 0.586 parts per minute, between the 0.595 estimated by \citet{Chiang2001} and the 0.55 recorded in the plant.

For the design study we give every machine a one-minute cycle, the cycle that \citet{Chiang2001} considered for the two slowest operations. Both decompositions then apply, and the failure and repair probabilities per cycle equal the corresponding rates per minute numerically. With the plant capacities capped at 40, which we call the source buffers (232 places in all), this line produces 45.25 parts per hour, and with 40 places in every buffer only 47.5. We set three targets, 45, 48 and 51 parts per hour. The two higher ones cannot be reached with buffers alone and require faster repairs. Each of the seven machines with efficiency below 0.95 can have its mean downtime halved by doubling its repair probability $r_i$, giving $2^7=128$ repair configurations.

For each repair configuration a greedy search starts with two places in every buffer. At each step the search tries one more place in each buffer below 40 places and keeps the allocation with the highest estimated throughput. The allocations kept form a path. The search stops for each target at the first allocation whose estimate reaches it. For each number $u$ of improved machines, the configuration that meets the target with the fewest places gives one point on the design frontier. The 128 paths require about 285,000 evaluations.

We run separate searches with the Transformer, simulation, DDX and MFM. The allocation at which a search stops is an unchecked design. The check follows the same path to the first allocation that reaches the target in simulation.

The Transformer ensemble (Section~\ref{sec:training-protocol}) evaluates all moves at each step in one batch on a V100 GPU. The simulation searches use $10^6$ or $2\cdot10^7$ parts per evaluation, with common random numbers across moves. For the check, we take up to three configurations with the smallest estimated capacities for each target and number of improved machines. On each path, exponential search followed by bisection finds the first allocation to reach the target in simulation (10 replications of 2 million parts per allocation). The smallest of these capacities gives the checked design. A final simulation measures the throughput of every unchecked and checked design, with independent random numbers and 50 replications of 4 million parts. Its 95\% intervals have half-widths of about 0.04\% of throughput.

\begin{figure}[!hb]\centering
\includegraphics{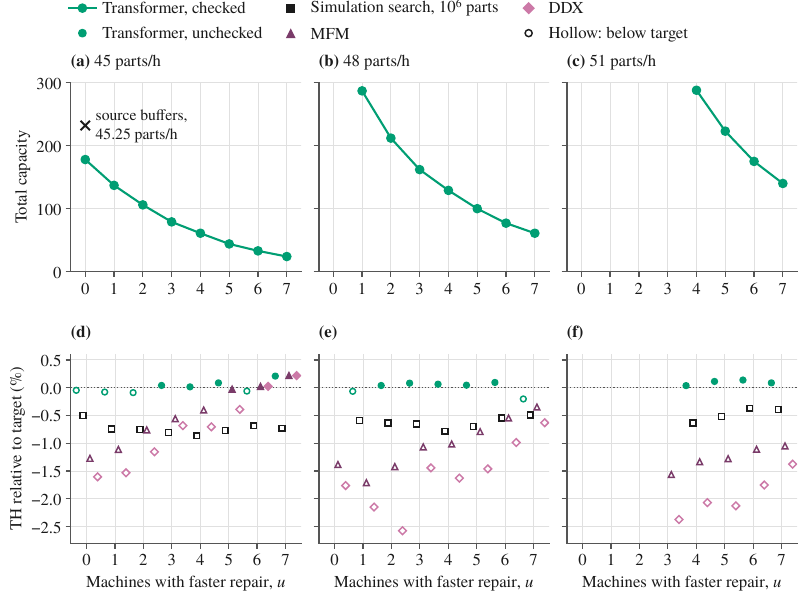}
\caption{Buffer and repair choices for the camshaft line. Panels (a)--(c) give the total buffer capacity of the checked Transformer designs for each target and number of improved machines. The cross marks the source buffers. Panels (d)--(f) give the percentage deviations from target throughput in the final simulation of the unchecked designs. Hollow symbols mark designs whose 95\% interval lies below the target. The simulation-search points use the first of the five sets of random numbers in Table~\ref{tab:buffer}.}\label{fig:camme}
\end{figure}

The checked Transformer designs in Figure~\ref{fig:camme}a--c reach 45 parts per hour without faster repairs using about three quarters of the 232 places in the source buffers. At 48 parts per hour, each additional machine with faster repairs saves tens of buffer places. The target of 51 parts per hour requires at least four improved machines. If improving one machine costs as much as 25 buffer places, the cheapest checked design for 48 parts per hour improves five machines and uses about 100 places.

An overestimate can stop a search before the line reaches its target. Along its search paths the Transformer overestimates throughput by 0.18\% on average. Its bias falls from about 0.3\% with small buffers (mean $N_i$ of 2--10) to about 0.1\% with large ones (20--40). On the same allocations, DDX and MFM overestimate throughput by 1.6\% and 1.1\% on average. Their errors increase with buffer size, from near zero at minimum capacity to almost 2\% for DDX and 1.4\% for MFM with large buffers. The Transformer overestimates throughput by much less where its searches stop, because most of its bias occurs earlier on the paths, at smaller buffers.

In the final simulation of the unchecked Transformer designs, throughput is on average 0.03\% above target and at worst 0.20\% below. The line can reach 19 combinations of target and number of improved machines. In 11 of them the 95\% interval of the unchecked Transformer design lies above the target, in two it contains the target and in six it lies below (Figure~\ref{fig:camme}d--f).

Nearly all unchecked DDX and MFM designs fall short (Table~\ref{tab:buffer}). Both methods also return designs for two combinations that the line cannot reach even with 40 places in every buffer, 48 parts per hour without improvements and 51 with three improved machines. At the same cost of 25 places per machine, DDX selects four machines and 103 places for the target of 48 parts per hour. This design produces 47.22 parts per hour.

The simulation search accepts the first allocation whose estimate reaches the target, so a positive sampling error can also stop it too early. All configurations share one set of random numbers, and with $10^6$ parts the relative standard deviation of a throughput estimate has a median of 0.39\%. When the search is repeated with five sets of random numbers, 74 of the 95 designs fall below target (Table~\ref{tab:buffer}). Even with $2\cdot10^7$ parts, 14 of the 19 confidence intervals lie just below target.

After the check, every evaluator has 18 of its 19 intervals wholly above target. The remaining interval contains the target of 48 parts per hour with one improved machine. In 15 cases the checked capacities agree within three places. The checked Transformer design uses 2.9 places more on average than the smallest checked design found by any evaluator, with a median difference of one place.

The largest gap occurs at 48 parts per hour with one improved machine (287 places against 266). The Transformer brings several buffers to their limit of 40 places, while simulation and MFM distribute the places more evenly. The check only moves the stopping point along the path that the Transformer chooses, so it cannot undo these early assignments. At 51 parts per hour, other searches keep the last buffer at its minimum in three cases where the Transformer uses more places. On those allocations with the last buffer at its minimum, the Transformer underestimates throughput by 0.2\% to 0.4\%.

\begin{table}[t]\centering\footnotesize
\caption{Greedy searches over the 128 repair configurations. For unchecked designs, Mean and Worst give percentage deviations from target throughput in the final simulation, and Below counts the 95\% intervals wholly below target. For checked designs, Check gives the worker time of the check run alone. Extra places is the mean excess over the smallest checked capacity for the same target and number of improved machines, across the 19 feasible pairs. Workers and Check sum elapsed seconds across 46 worker processes per node. Each node has two 14-core Intel Xeon Gold 5120 processors, so worker time includes time sharing a core and differs from core-hours of CPU use.}\label{tab:buffer}
\setlength{\tabcolsep}{4pt}
\begin{tabular}{lrrrrrrr}
\toprule
Evaluator & \multicolumn{2}{c}{Search} & \multicolumn{3}{c}{Unchecked designs} & \multicolumn{2}{c}{Checked designs}\\
\cmidrule(lr){2-3}\cmidrule(lr){4-6}\cmidrule(lr){7-8}
 & Wall & Workers & Mean & Worst & Below & Check & Extra\\
 & (s) & (worker-s) & (\%) & (\%) & & (worker-s) & places\\
\midrule
Transformer$^a$ & 9.0 & -- & $+0.03$ & $-0.20$ & 6/19 & 2,072 & 2.9\\
Simulation, $10^6$ parts & 703 & 29,563 & $-0.36^b$ & $-0.86$ & 74/95 & 3,477 & 0.2\\
Simulation, $2\cdot10^7$ parts & 4,492$^c$ & 489,155 & $-0.06$ & $-0.11$ & 14/19 & 2,164 & 0.0\\
DDX & 36 & 1,040 & $-1.34$ & $-2.57$ & 19/21 & 4,738 & 0.3\\
MFM & 68 & 2,679 & $-0.88$ & $-1.71$ & 18/21 & 4,318 & 0.2\\
\bottomrule
\multicolumn{8}{p{0.76\linewidth}}{\footnotesize $^a$ One GPU batch per greedy step. $^b$ Mean, Worst and Below cover five sets of random numbers. Their means range from $-0.64\%$ to $+0.20\%$, with a standard deviation of 0.38 percentage points. The other columns use the first set. $^c$ On three nodes.}
\end{tabular}
\end{table}

The Transformer search took 9.0~s on one GPU. Checking its designs took another 49~s on one CPU node. On the same CPU node, the search by simulation with $10^6$ parts took 13~min including its check. Using $2\cdot10^7$ parts per evaluation increased the computing time of the search more than tenfold (Table~\ref{tab:buffer}). With their two-machine blocks in closed form, both decompositions searched 10 to 20 times faster than simulation with $10^6$ parts, but their unchecked designs fall furthest below the targets. After the check all evaluators reach nearly the same frontier. On average the Transformer designs are the closest to their targets before the check, and checking them takes the least computing time.

The camshaft study asks how many buffer places a throughput target requires. In the second study the number of places is fixed, and the search looks for the allocation with the highest throughput. Starting from an equal allocation, it moves places between pairs of buffers, eight at a time, then four, two and one, as long as a move raises the estimated throughput. The seven synthetic lines include transfer lines of 15--60 machines and BAS lines of 10--40 stations with different processing-time distributions. We test two to five total capacities per line, giving 20 instances.

In 18 of the 20 instances the best allocation found by any evaluator raises simulated throughput by at least 0.3\% over the equal allocation. On these 18 instances the Transformer allocations fall short of the best throughput found by 0.02\% on average and by at most 0.08\%. The median search time for the Transformer is about one second on one GPU. Simulation with $10^6$ parts per evaluation reduces the mean shortfall to 0.01\% and takes a median of 139~s on the CPU node. On the 11 transfer-line instances, DDX allocations fall short of the best throughput found by 0.05\% on average, and its search takes a median of 16~s on the CPU node.


\section{Discussion and limitations}\label{sec:discussion}

The speed of the model in a design search rests on simulation done in advance. Simulating the four groups of training lines and the test sets took about 1,700 core-hours on Intel Xeon Gold 5120 processors, a one-off cost for the kinds of line in the training data. A GPU evaluates a line in about a millisecond on its own and in much less time per line in a batch. A simulation precise enough for a training label takes a few core-seconds per line, and the decompositions take from under a millisecond to tens of seconds per line, depending on its length and on the iterations needed.

\begin{figure}[!t]\centering
\includegraphics{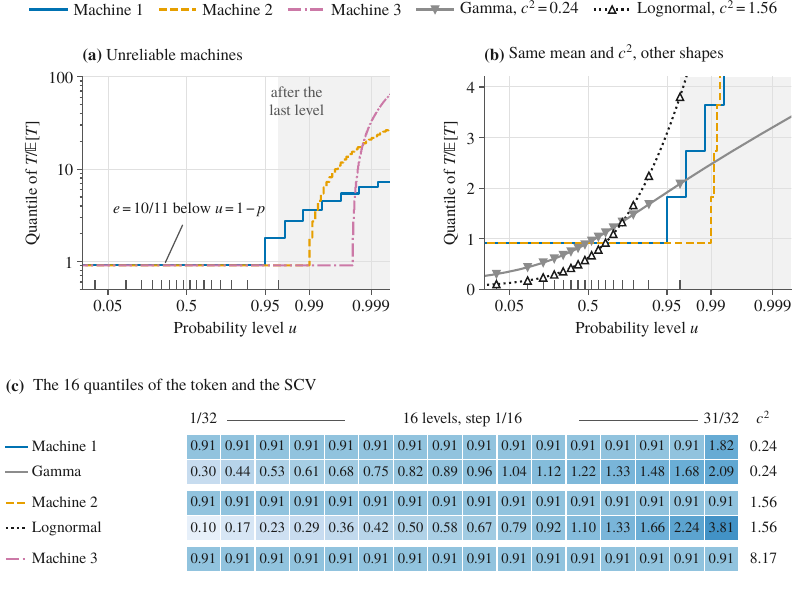}
\caption{Processing-time distributions represented in the station token. (a) Quantile functions of $T/\mathbb{E}[T]$ for three machines of equal efficiency, with ticks at the 16 token levels and shading above the highest level, $31/32$. (b) Quantiles of machines~1 and~2 and of gamma and lognormal distributions with unit mean and the respective SCVs of the two machines. Markers show the token quantiles. Both panels use a logit scale on the horizontal axis. (c) The 16 quantiles and the SCV for each distribution.}\label{fig:token}
\end{figure}

What the model can tell apart is limited by the station token. Its 16 quantiles separate the failing machines of Section~\ref{sec:failures} from gamma and lognormal distributions with the same mean and SCV (Figure~\ref{fig:token}b,c). The highest quantile level is $31/32$. If a machine fails on fewer than one part in 32, even this quantile remains at the base time. All 16 quantiles of $\tau_i/t_i$ then equal the base time divided by the mean, which is the efficiency of the machine, and the token sees how often and how long it is repaired only through the SCV (Figure~\ref{fig:token}a,c). For these machines the token is still enough, because with geometric repairs the efficiency and the SCV determine the failure and repair probabilities, and with the mean they determine the whole distribution. For other distributions, two stations can share the mean, the SCV and all 16 token quantiles and still differ in their tails, and the model cannot tell them apart.

Transfer lines show how much the training data matter. Trained on reliable machines under CONWIP or BAS, M$_\mathrm{gen}$ has large errors on transfer lines even when its BAS capacities match the BBS capacities pair by pair. M trains on BBS lines with failures and is more accurate than both decompositions on the random grid, including its longest lines. The decompositions are more accurate on the three-machine grid, where nearly every line includes a machine less efficient than any in training. For new parameters within the same simulation model, the designer can extend the generator and retrain, which takes about 4~h per network on one V100 GPU.

\phantomsection\label{sec:scope}
The results are limited to lines with one part type and one machine per station. Open lines have unrestricted supply and outlet, and CONWIP lines have unlimited buffers or finite BAS buffers. Failures are operation dependent and repairs are geometric. A machine with time-dependent failures can fail while it waits for a part or for buffer space, so Proposition~\ref{prop:ddx} does not apply. The held-out uniform family tests only a new shape, since its SCV lies within the training range. In all our tests the quantiles come from known distributions. We have not measured the error that arises when they are estimated from a few hundred shop-floor observations. The camshaft designs start from published plant parameters, but they were evaluated by simulation and not on the plant.

If the model also gave a calibrated estimate of its own error, simulation could be limited to the allocations where that error could change the decision. The simulations that produce the throughput labels could also supply training data on work in process and flow time. Assembly, rework and multiple part types would require a model of routes beyond the serial line.

\section{Conclusions}\label{sec:conclusions}

A designer who enlarges a buffer or shortens a repair wants to know how many parts per hour the line will deliver. Simulation answers this question for any line, but a design search asks it thousands of times. This paper shows that one Transformer, trained once on simulated lines, gives the answer in about a millisecond for open lines under either blocking rule and for CONWIP lines, including lines whose machines fail during operation.

The model reads the stations in the order in which parts visit them. Each station is described by the mean, the variance and the quantiles of its processing times, and a machine that fails is described by the time its parts take including repairs. When processing times vary a lot, the shape of their distribution matters, and a mean and a variance are not enough to describe a station. When buffers are finite, the effect of a station depends on where it stands in the line and on the stations around it, so the model needs their order and their interaction. Within the training lengths, a recurrent network that reads the same station descriptions is about as accurate. The Transformer retains its accuracy better on BAS lines longer than any used in training.

In the camshaft study the model compares the candidate repairs and buffer allocations in seconds, and simulation then checks only the selected designs to find how much buffer space each throughput target requires.

The model generalises well beyond the lines it was trained on. It remains accurate on a family of processing-time distributions absent from training, on transfer lines generated independently of the training data and on lines longer than any used in training. Its reach is set by the kinds of line that the training data contain. Lines with failures that occur while a machine waits are not yet among them, and the same procedure can extend the model to them by simulating such lines, adding them to the training data and training the network again. Lines with assembly stations also need a description of how their routes merge before they can be added.

\section*{Acknowledgements}
The experiments were run on the I.Bi.S.Co. high-performance computing infrastructure of the University of Naples Federico II.

\section*{Declaration of generative AI use}
During the preparation of this work the author used Claude Opus 5.5 (Anthropic) for the stylistic revision of the text. The author reviewed and edited the content and takes full responsibility for the publication.

\section*{Disclosure statement}
No potential conflict of interest was reported by the author.

\section*{Funding}
This work has been funded by project code PIR01\_00011 `IBISCo', PON 2014-2020, for all three entities (INFN, UNINA and CNR). This research received no other specific grant from any funding agency in the public, commercial, or not-for-profit sectors.

\section*{Notes on contributor}
Silvestro Vespoli is a tenure-track Assistant Professor in Industrial Mechanical Systems at the Department of Chemical, Materials and Production Engineering of the University of Naples Federico II, Italy. He studies how to design, manage and control production systems using control models, data science, artificial intelligence and forecasting.

\section*{Data availability statement}
The simulator, the data generators, the trained models and the analysis scripts are openly available at \url{https://github.com/SimulationLabIndustry4-0/throughput-transformer}.

\bibliographystyle{tfcad}
{\urlstyle{same}
\bibliography{refs}}

\appendix
\section{Proof of Proposition~\ref{prop:ddx}}\label{app:proof}

Cycle $t = 1, 2, \dots$ ends at time $t$, and $n_i(t)$ is the number of parts in buffer $i$ at time $t$. A part enters buffer $i$ when machine $i$ completes it and leaves when machine $i+1$ completes it, so $n_i(t)$ counts the part on which machine $i+1$ is working. If $c_i(t)$ counts the parts machine $i$ has completed by time $t$, then $n_i(t) = c_i(t) - c_{i+1}(t)$.

The randomness of the line can be indexed by parts instead of cycles. A machine draws a failure only in a cycle in which it is up and able to work, and once repaired it completes the part without a new draw. For each part, machine $i$ therefore makes exactly one failure draw $B_i(m)$ and, if it fails, a sequence of repair draws whose length is $G_i(m)$. These variables are independent and distributed as in \eqref{eq:T}.

Suppose machine $i$ has completed part $m-1$ by the end of cycle $s$ and is able to work in cycle $s+1$. Its input buffer decreases and its output buffer increases only when machine $i$ completes a part. Until part $m$ is completed, $n_{i-1}$ cannot fall and $n_i$ cannot rise, so the machine remains able to work. Starvation and blocking cannot interrupt the part, and the machine completes it at the end of cycle $s + T_i(m)$.

It remains to find the first cycle in which machine $i$ can start part $m$. A machine that completes a part is up, and it cannot fail while it waits, so after completing part $m-1$ at $D_i(m-1)$ it waits only for a part upstream and room downstream. Using the levels at the end of cycle $s$, it is not starved if $n_{i-1}(s) > 0$, that is $c_{i-1}(s) \ge m$, or $D_{i-1}(m) \le s$. It is not blocked if $n_i(s) < N_i$, that is $m - 1 - c_{i+1}(s) < N_i$, or $D_{i+1}(m-N_i) \le s$. The first admissible $s$ is the maximum in \eqref{eq:ddx-bbs}, and the completion time is that maximum plus $T_i(m)$. The right-hand side involves part $m$ at machine $i-1$ and parts $m-1$ and $m-N_i \le m-1$ at machines $i$ and $i+1$, so induction on $m$ and, for fixed $m$, on $i$ proves \eqref{eq:ddx-bbs} on every sample path. Equation~\eqref{eq:ddx-bbs} is the BBS recursion of Section~\ref{sec:sim} with processing times $T_i(m)$, so the two lines have the same departure process and the same throughput. \hfill$\square$
\end{document}